\documentclass{article}
\usepackage{amsmath}
\usepackage{amssymb}
\usepackage{amsthm}
\usepackage{todonotes}
\usepackage[
backend=biber,
style=alphabetic,
sorting=ynt
]{biblatex}

\usepackage{etoolbox}

\newtheorem*{rep@theorem}{\rep@title}
\newcommand{\newreptheorem}[2]{%
\newenvironment{rep#1}[1]{%
 \def\rep@title{#2 \ref{##1}}%
 \begin{rep@theorem}}%
 {\end{rep@theorem}}}
\newreptheorem{theorem}{Theorem}

\newtheorem{theorem}{Theorem}
\newtheorem{lemma}[theorem]{Lemma}
\newtheorem{corollary}[theorem]{Corollary}
\newreptheorem{corollary}{Corollary}

\newtheorem{conjecture}[theorem]{Conjecture}
\newtheorem{claim}{Claim}

\newif\ifinproof
\newcounter{proofid}        

\makeatletter
\AtBeginEnvironment{proof}{%
  \edef\saved@claim{\the\value{claim}}
  \setcounter{claim}{0}%
  \stepcounter{proofid}%
  \edef\current@proofid{\arabic{proofid}}%
  \inprooftrue
}
\AtEndEnvironment{proof}{%
  \setcounter{claim}{\saved@claim}
}
\AtBeginEnvironment{claim}{%
  \ifinproof\else
    \PackageError{claim}{Claim environment used outside a proof}
      {Put the claim inside a proof environment.}%
  \fi
}
\renewcommand{\theHclaim}{\current@proofid.\arabic{claim}}
\makeatother

\theoremstyle{definition}
\newtheorem{definition}[theorem]{Definition}
\newtheorem*{def*}{Definition}

\newenvironment{claimproof}[1]{\par\noindent\emph{Proof of claim.}\space#1}{\hfill $\dashv$\\}

\renewcommand{\P}{\mathbb{P}}

\newcommand{\U}{\mathcal{U}}

\NewDocumentCommand{\pkl}{o}{%
  \IfNoValueTF{#1}
    {P_\kappa(\lambda)}
    {P_{\kappa_{#1}}(\lambda_{#1})}%
}

\newcommand{\res}{\upharpoonright}
\renewcommand{\l}{\langle}
\renewcommand{\r}{\rangle}

\DeclareMathOperator{\cf}{cf}
\DeclareMathOperator{\id}{id}
\DeclareMathOperator{\crit}{crit}
\DeclareMathOperator{\ot}{ot}

\title{On Supercompact Prikry Sequences}
\author{Ben-Zion Weltsch}

\begin{document}

\maketitle

\begin{abstract}
    It is a well-known folklore fact that given a Prikry sequence $c$ and another Prikry sequence $d \in V[c]$, we must have $d \subseteq^* c$.
    That is, $c$ is \emph{maximal} among all Prikry sequences in $V[c]$.
    Woodin conjectured that supercompact Prikry sequences satisfy the same maximality property.
    This maximality property is deeply related to the structure of iterated ultrapowers by supercompact measures.
    We prove a structural result on these iterations, and as a consequence we are able to prove Woodin's conjecture.
\end{abstract}

\section{Introduction}

It is a well-known folklore fact that in the context of classical Prikry forcing, Prikry sequences are \emph{maximal}.
That is, suppose $U$ is a normal measure over an ordinal, $c$ is a Prikry-generic sequence with respect to $U$, and $d \in V[c]$ is another such sequence.
Then $d$ is, besides finitely many points, a subsequence of $c$; in other words, $d \subseteq^* c$.
This property has been extremely useful in the theory of Prikry forcing \cite{gitik-kanovei-koepke}, \cite{benhamou-gitik-magidorquotients}, \cite{schimmerling-zhang}.
Hamkins abstracted this notion into the maximality property:
\begin{def*}
    An ultrafilter $U$ has the \emph{maximality property} if whenever $c$ is a Prikry-generic sequence with respect to $U$, and $d \in V[c]$ is another such sequence, then $d$ is, besides finitely many points, a subsequence of $c$.
\end{def*}
Supercompact Prikry forcing is a generalization of classical Prikry to, of course, supercompactness measures.
Whereas classical Prikry forcing adds an $\omega$-cofinal sequence of ordinals to a measurable cardinal guided by a normal measure, supercompact Prikry forcing adds a sequence $\omega$-cofinal in $\pkl$ guided by a supercompactness measure.
This generalization is due to Magidor in his paper on the failure of SCH at $\aleph_\omega$ \cite{magidorsch}, and has seen numerous applications since; see for instance \cite{Gitik2010, dimauncountable}.
It is natural to wonder if this same maximality property holds for supercompact Prikry sequences.
Some time in the 1990s, Woodin conjectured that supercompact Prikry sequences are indeed maximal.
Soon after, Hamkins showed that all \emph{strongly normal} supercompact measures have the maximality property \cite{hamkins}.
However, Solovay showed that not all supercompact measures are strongly normal \cite{menas}.

Hamkins obtains his result by recasting the maximality property in terms of iterated ultrapowers, using a generalization of the Bukovsk\'y--Dehornoy phenomenon.
This so-called phenomenon is a vague thesis which states that the $\omega$-length iteration of a measure $U$ produces a sequence generic for a corresponding Prikry forcing over the $\omega$th iterate, in a canonical way; we will give a precise formulation in the next section.
The maximality property for Prikry sequences is equivalent to the statement that this corresponding canonical Prikry sequence over the $\omega$th iterate is in fact the \emph{only} Prikry sequence over the $\omega$th iterate (up to finite changes).

In this paper, we extend Hamkins's result and confirm Woodin's conjecture that \emph{all} supercompactness measures have the maximality property.
There are just a few ingredients in the proof.
We follow Hamkins in recasting the problem in terms of iterated ultrapowers using the Bukovsk\'y--Dehornoy phenomenon, and we prove a structural result on iterated ultrapowers of supercompact measures.
In this context, the failure of maximality yields a nontrivial factor embedding between iterated ultrapowers of the measure.
We show that a sufficiently closed embedding (like a supercompactness embedding) cannot produce such a factor embedding.
We will apply the Kunen inconsistency \cite{kunen71} and ideas of Solovay \cite{menas} to this factor embedding to get a contradiction.

This paper is organized as follows:
Section $2$ lays out some basic preliminaries and definitions, and Section $3$ contains the proof of the main theorem:
\begin{reptheorem}{theorem: main theorem}
    Suppose $\U$ is a normal, fine ultrafilter on $\pkl$.
    Then $\U$ has the maximality property.
\end{reptheorem}
We will then finish the section by deriving a familiar fact from classical Prikry forcing.
\begin{repcorollary}{corollary: same models}
    Suppose $\U$ is a normal, fine ultrafilter on $\pkl$, and $c,d$ are both supercompact Prikry sequences with respect to $\U$.
    Then $V[c] = V[d]$ iff $c$ and $d$ agree on a tail.
\end{repcorollary}

\section{Preliminaries}
In this section we lay out the appropriate preliminaries on supercompactness and Prikry-type forcing.
\subsection{Supercompact Measures and Embeddings}

\begin{definition}
    For two cardinals $\kappa \leq \lambda$, we define $\pkl = \{ x \subseteq \lambda : |x| < \kappa \}$.
    For $x,y \in \pkl$ we set $x \prec y$ if $x \subseteq y$ and $|x| < |\kappa \cap y|$.
    A filter $F$ over $\pkl$ is \emph{fine} if for all $\alpha < \lambda$, $\{ x \in \pkl : \alpha \in x \} \in F$.
    $F$ is \emph{normal} if whenever $A_x \in F$ for all $x \in \pkl$,
    \[ \Delta_x A_x = \{ y \in \pkl : \forall x\, (x \prec y \Rightarrow y \in A_x) \} \in F \]
    In other words, $F$ is closed under diagonal intersections.
    $F$ is \emph{strongly normal} if there is $X \in F$ such that whenever $A_x \in F$ for $x \in X$,
    \[ \Delta^*_x A_x = \{ y \in \pkl : \forall x \in X\, (x \subsetneq y \Rightarrow y \in A_x) \} \in F \]
\end{definition}

\begin{definition}
    A cardinal $\kappa$ is \emph{$\lambda$-supercompact} if there is a normal, fine ultrafilter over $\pkl$.
    A cardinal $\kappa$ is \emph{supercompact} if it is $\lambda$-supercompact for all $\lambda \geq \kappa$.
\end{definition}
It is well-known that $\kappa$ is $\lambda$-supercompact iff there is an elementary embedding $j : V \to M$ such that ${}^\lambda M\subseteq M$ with $\crit(j) = \kappa$, and $\lambda < j(\kappa)$.
Such an elementary embedding is given by the ultrapower of $V$ by a normal, fine ultrafilter on $\pkl$.
We recall that in such an ultrapower, $\kappa = [x \mapsto \kappa \cap x]_\U$, $\lambda = [x \mapsto \ot(x)]_\U$, and $j[\lambda] = [\id]_\U$.

Here is the forcing of interest in this paper.
\begin{definition}
    Let $\U$ be a normal, fine ultrafilter on $\pkl$.
    We define \emph{supercompact Prikry forcing} (with respect to $\U$) as the poset $\P_\U$ of all pairs $(s,A)$ such that $s$ is a finite $\prec$-increasing sequence of elements of $\pkl$ and $A \in U$.
    We say $(s,A) \leq (t,B)$ iff 
    \begin{enumerate}
        \item $t$ is an initial segment of $s$.
        \item $A \subseteq B$.
        \item $s \setminus t \subseteq B$.
    \end{enumerate}
\end{definition}
If $G \subseteq \P_\U$ is generic over $V$, then $c = \bigcup \{ s : (s,A) \in G \}$ is the corresponding \emph{Prikry sequence}.
Then $c$ is a $\prec$-increasing $\omega$-sequence of elements of $\pkl$, and by genericity it is $\prec$-cofinal in $\pkl$.
It is easy to see that $\l c_n \cap \kappa : n \in \omega \r$ is cofinal in $\kappa$, and $\l \sup(c_n) : n \in \omega \r$ is cofinal in $\lambda$, so both (and all regular cardinals in between) have cofinality $\omega$ in the extension; in fact $\lambda$ is collapsed to $\kappa$.
Moreover, $\kappa$ remains a cardinal in the extension.

Here is the main property of Prikry sequences we are interested in:
\begin{definition}
    An ultrafilter $\U$ on $\pkl$ has the \emph{maximality property} if whenever $c$ is a $\U$-Prikry sequence over $V$ and $d \in V[c]$ is another $\U$-Prikry sequence, then $d \subseteq^* c$.
\end{definition}
It is a well-known folklore fact that the analogous property holds for the classical Prikry forcing with a normal measure on an ordinal.
The main purpose of this paper is to confirm the following conjecture of Woodin.
\begin{conjecture}(Woodin)
    Every normal, fine ultrafilter on $\pkl$ has the maximality property.
\end{conjecture}

\subsection{Iterated Ultrapowers and Canonical Seeds}

\begin{definition}
    Let $j : M \to N$ be elementary, $U \in M$ an ultrafilter, and $a \in N$.
    We say $a$ is a \emph{seed} for $U$ via $j$ if $U$ is an ultrafilter on a set $Y \in M$ and for all $X \subseteq Y$ in $M$,
    \[ X \in U \iff a \in j(X) \]
    In this case we will write $U = D(j,a)$, the ultrafilter \emph{derived} from $j$ and $a$.
\end{definition}
The following lemma about seeds is a well-known folklore fact.
\begin{lemma}\label{lemma: factor triangle}
    Suppose $j : M \to N$ is elementary, $Y \in M$, and $a \in N$.
    Let $D = D(j,a)$, and $M_D = \text{Ult}(M,D)$, and let $j_D : M \to M_D$ be the ultrapower map.
    Set $k : M_D \to N$ by $k([f]_D) = j(f)(a)$.
    Then $k$ is elementary and $j = k \circ j_D$.
\end{lemma}

If $j$ is an ultrapower embedding, then there is a canonical choice for a seed; in fact, there is a canonical choice in each iterated ultrapower.
In this paper, we are only concerned with iterations of finite length.
We refer the reader to the excellent \cite{jech} for standard definitions and notation regarding iterated ultrapowers.
To summarize, $V = M_0$, $M_n$ is the $n$th iterated ultrapower of $V$ by $U$, and $j^U_{n,m}$ for $n < m$ are the corresponding iteration maps; we will drop $U$ when it is clear from context.
If $\kappa =\crit(j_{0,1})$ then we call $\l j^U_{0,n}(\kappa) : n \in \omega \r$ the \emph{critical sequence} of $U$ ($j_{0,0}$ is the identity).
\begin{definition}(Hamkins)
    Let $U$ be a $\sigma$-complete ultrafilter.
    The \emph{canonical $i$th seed of $U$ via $j_{0,n}$} is $\nu^n_i = j_{i+1,n}([\id]_{j_{0,i}(U)})$, for $i < n$.
    The \emph{canonical seed $n$-sequence of $U$} is the sequence $\l \nu^n_i : i < n \r$.
\end{definition}
The $\nu^n_i$'s are indeed seeds, as $U = D(j_{0,n},\nu^n_i)$ for all $i < n$.
For example, in the case that $U$ is a normal ultrafilter over a measurable cardinal $\kappa$, we have $\nu^n_0 = j_{1,n}([\id]_U) = j_{1,n}(\kappa) = \kappa$.
Similarly, $\nu^n_i = j_{0,i}(\kappa)$, so the canonical seeds are simply the critical sequence.
The analysis of non-canonical seeds will be key, by the following theorem of Hamkins.
\begin{theorem}\label{theorem: hamkins}(Hamkins \cite{hamkins})
    Let $\U$ be a normal, fine ultrafilter.
    $\U$ has the maximality property iff for all $n$, the only seeds for $\U$ via $j^\U_{0,n}$ are on the canonical seed sequence.
\end{theorem}
So the failure of the maximality property is characterized by the existence of a non-canonical seed.
A non-canonical seed also produces a nontrivial factor embedding between iterated ultrapowers.
This can be proved easily using Lemma \ref{lemma: factor triangle}.
\begin{lemma}\label{lemma: get a factor map}
    Suppose $a$ is a non-canonical seed for $\U$ via $j_{0,n}$.
    Then there is an elementary $k : M_1 \to M_n$ such that $k \circ j_{0,1} = j_{0,n}$ and $k(j_{0,1}[\lambda]) = a$.
    In particular, $k \neq j_{1,n}$.
\end{lemma}

We will use the following basic facts about iterated ultrapowers of supercompactness measures.
The first two are folklore, and the third is proven by an easy induction using the second point.
\begin{lemma}\label{lemma: canon}
    Let $\U$ be a normal, fine ultrafilter on $\pkl$ with critical sequence $\l \kappa_n : n \in \omega \r$, 
    and $1 \leq n < \omega$.
    Then
    \begin{enumerate}
        \item 
        $M_n$ is closed under $\lambda^{<\kappa}$-sequences.
        \item $|j[\lambda]|^{M_1} = \lambda < \kappa_1$, $\kappa_1 \cap j[\lambda] = \kappa$, and $\nu^n_0 = j_{1,n}(j[\lambda]) = j_{0,n}[\lambda]$.
        \item $j_{1,n}$ is the $(n-1)$-st iteration map of $M_1$ by $j(\mathcal U)$, computed in $M_1$, and its canonical seeds are $\nu^n_1, \dots, \nu^n_{n-1}$.
    \end{enumerate}
\end{lemma}

Finally, we will also use the following form of the Kunen inconsistency.
\begin{theorem}\label{theorem: kunen inconsistency}(Kunen \cite{kunen71})
    Suppose $M$ and $N$ are models of ZFC with $N \subseteq M$ and ${}^\omega M \subseteq M$, and $j : M \to N$ is elementary with $\crit(j) = \kappa$.
    Let $\lambda = \sup\{j^n(\kappa) : n \in \omega \}$, where $j^n = j \circ \ldots \circ j$, $n$ times. 
    Then $N$ is not closed under $\lambda$ sequences.
\end{theorem}
When $j$ is an ultrapower map, $j^n(\kappa) = j_{0,n}(\kappa)$ (although $j^n \neq j_{0,n}$ in general), so $\lambda$ is the supremum of the first $\omega$ entries of the critical sequence.

\subsection{Solovay's Construction}
The main idea of the proof originates from Solovay's construction of a supercompact measure that is not strongly normal.
For completeness, we will sketch the simplest case of Solovay's construction here, as we believe it makes the proof of the main theorem easier to digest.
The construction (implicitly) uses the idea of a $U$-limit, and we will use the language of $U$-limits in our proof of the main theorem.
\begin{definition}
    Suppose $U$ is an ultrafilter on a set $X$ and $W_x$ is an ultrafilter on $A_x$ for $x \in X$.
    Then \emph{$U\text{-}\lim_x W_x$} is the ultrafilter on $\bigcup_x A_x$ defined by 
    \[ A \in U\text{-}\lim_x W_x \iff \{ x \in X  : A \cap A_x \in W_x \} \in U\] 
\end{definition}

\begin{theorem}(Solovay, \cite{menas})
    Suppose $\kappa$ is $\lambda$-supercompact where $\lambda > \kappa$ is measurable.
    Then there is a normal, fine ultrafilter on $\pkl$ that is not strongly normal.
\end{theorem}
\begin{proof}
    Suppose $j : V \to M$ witnesses the $\lambda$-supercompactness of $\kappa$ and $W$ is a normal measure on $\lambda$.
    To define $U$, given $X \subseteq \pkl$ we set
    \[ X \in U \iff \{ \alpha  <\lambda : j[\alpha] \in j(X) \} \in W \]
    In other words, $U = W\text{-}\lim D(j,j[\alpha])$.
    It is easy to see that $U$ is fine since $W$ is uniform, and $U$ is normal since $W$ is normal.
    To see that $U$ is not strongly normal, fix any $X \in U$; we find $A_x \in U$ for $x \in X$ with $\Delta^*_x A_x \notin U$.
    Let $T = \{ \alpha < \lambda : j[\alpha] \in j(X) \} \in W$, and since $W$ is uniform and $\kappa < \lambda$, we may fix $\alpha_0 \in T$ with $\alpha_0 \geq \kappa$.
    Let $f(y) = y \cap \alpha_0$ for $y \in \pkl$.
    For every $\beta > \alpha_0$ in $T$ we have $j(f)(j[\beta]) = j[\beta] \cap j(\alpha_0) = j[\alpha_0]$, and $j[\alpha_0] \in j(X)$ and $j[\alpha_0] \subsetneq j[\beta]$.
    Hence $Y = \{ y \in \pkl : f(y) \in X \text{ and } f(y) \subsetneq y \} \in U$.
    On the other hand, for each $x \in \pkl$ we have $j(x) = j[x] \neq j[\alpha_0]$, since $|x| < \kappa \leq |\alpha_0|$.
    So $A_x = \{ y \in \pkl : f(y) \neq x \} \in U$ for each $x \in X$.
    But $Y \cap \Delta^*_x A_x = \emptyset$: if $y$ were in both, then $x = f(y) \in X$ and $x \subsetneq y$, so $y \in A_x$, i.e. $f(y) \neq x$.
    So $\Delta^*_x A_x \notin U$, and as $X \in U$ was arbitrary, $U$ is not strongly normal.
\end{proof}
We also remark that while Kunen--Pelletier showed that the first $\lambda$ with a non-strongly normal supercompact measure on $\pkl$ is only ${\bf \Pi}^2_1$-indescribable \cite{kunenpelletier}, Solovay's example, which requires a measurable, remains the only explicit construction of a non-strongly normal measure we know of.

Finally, we will use the following lemma to show that certain sequences of derived ultrafilters belong to the target model of an embedding.
\begin{lemma}\label{lemma: transport}
    Let $i : M \to N$ be elementary, where $M$ and $N$ are transitive, $P(\pkl) \subseteq N \subseteq M$, and $N$ is closed under $\lambda$-sequences.
    Let $\delta \leq \lambda$ be inaccessible with $\delta \leq i(\kappa)$.
    Then $\l D(i,i[x]) : x \in P_\delta(\lambda) \r \in N$, where each $D(i,i[x])$ is over $P_\kappa(x)$.
\end{lemma}
\begin{proof}
    Since $\delta \leq \lambda$ is inaccessible, $|V_\delta| = \delta \leq \lambda$, so $V_\delta \subseteq N$ and $i \res V_\delta \in N$ by the closure of $N$.
    Let $x \in P_\delta(\lambda)$, let $\eta = \ot(x) < \delta$, and let $e_x : \eta \to x$ be the increasing enumeration of $x$.
    Then $i(e_x)[i[\eta]] = i[e_x[\eta]] = i[x]$.
    So for every $A \subseteq P_\kappa(x)$, letting $A_x  = \{ w \in P_\kappa(\eta) : e_x[w] \in A \}$, we have
    \[ i[x] \in i(A) \iff i[\eta] \in i(A_x) \]
    Since $A_x \in V_\delta$, this shows that $\l D(i,i[x]) : x \in P_\delta(\lambda) \r$ is definable in $N$ from $i \res V_\delta$.
\end{proof}

\section{The Main Theorem}

We begin with the following technical lemma due to Goldberg, which was shown to the author in private communication.
\begin{lemma}\label{lemma: gabe filter extension}
    Let $F$ be a normal filter on $\pkl$, $W$ an ultrafilter on $\pkl$.
    Suppose $F^*$ is a filter on $j_W(\pkl)$ such that $j_W [F] \subseteq F^*$ and $\{x : [\id]_W \prec x\} \in F^*$.
    Then $j_W(F) \subseteq F^*$.
\end{lemma}
\begin{proof}
    Let $A \in j_W(F)$ and represent $A = [ x \mapsto A_x]_W$ with $A_x \in F$.
    Let $B = \Delta_x A_x \in F$.
    Since $\{ y \in B : x \prec y\} \subseteq A_x$ for $W$-almost all $x$, we have $j_W(B) \cap \{ x : [\id]_W \prec x \} \subseteq A$.
    Both sets on the left are in $F^*$, so $A \in F^*$.
\end{proof}
Now we will prove the main theorem in a series of claims.
\begin{theorem}\label{theorem: main theorem}
    Suppose $\U$ is a normal, fine ultrafilter on $\pkl$.
    Then $\U$ has the maximality property.
\end{theorem}
\begin{proof}
    First a word on the structure of the proof, which will be presented in a series of claims.
    What we will prove, in effect, is the following ``fact'' about factor maps between iterates of $\U$:
    \[ \tag{$*$} \parbox{0.8\textwidth}{\centering Suppose $k : M_1 \to M_n$ is elementary and \\ $k \circ j_{0,1} = j_{0,n}$ and $k \neq j_{1,n}$. Then $k(\kappa) > \lambda$.} \]
    First we will show that if there is a non-canonical seed, then there is a seed whose factor map $k$ violates $(*)$.
    We will use $k$ to derive a sequence of ultrafilters and show that $\U$ is a $\U^*$ limit of these derived ultrafilters for some $\U^* \in M_n$.
    Finally we shall argue that enough of $k$ is in $M_n$ so that the sequence of these derived ultrafilters is in $M_n$, which will yield a contradiction since of course an ultrafilter cannot be in its own ultrapower ($M_n \subseteq M_1$).

    Now, suppose towards a contradiction that $\U$ does not have the maximality property.
    By Theorem \ref{theorem: hamkins}, $\U$ has a non-canonical seed via some $j_{0,n}$.
    The following claim is based on Goldberg's proof of the maximality property in the case that $\lambda$ is regular, which again was shown to the author in private communication.
    \begin{claim}\label{claim: there is an ugly seed}
    There is some $n$ such that $\U$ has a seed $a$ via some $j_{0,n}$ such that $\nu^n_0 \subsetneq a$ and $|\kappa_n \cap a|^{M_n} \leq \lambda$.
    \end{claim}
    \begin{claimproof}
        Let $n \geq 1$ be least such that $\U$ has a non-canonical seed $a$ via $j_{0,n}$.
        Let $D = D(j_{1,n},a)$ so $D \in M_1$ is a $\kappa_1$-complete $M_1$-ultrafilter over $\pkl[1]$, containing $j_{0,1}[\U]$.
        Let $C_\alpha = \{ x \in \pkl : \alpha \in x\}$.
        Since $M_1$ is closed under $\lambda$-sequences, $\l j_{0,1}(C_\alpha) : \alpha < \lambda \r \in M_1$.
        Hence $\{x \in \pkl[1] : j_{0,1}[\lambda] \subseteq x \} \in D$.
        Since $|j[\lambda]|^{M_1} = \lambda$, exactly one of the following sets is in $D$:
        \begin{enumerate}
            \item $\{ j_{0,1}[\lambda] \}$
            \item $\{ x \in \pkl[1] : j_{0,1}[\lambda] \prec x \}$
            \item $ \{x \in \pkl[1] : j_{0,1}[\lambda] \subsetneq x \text{ and } |\kappa_1 \cap x| \leq \lambda \}$
        \end{enumerate}
        In the first case, $a = j_{1,n}(j[\lambda]) = \nu^n_0$ which is on the canonical seed sequence.

        In the second case, by Lemma \ref{lemma: gabe filter extension} we have $D = j_{0,1}(\U)$.
        So $a$ is a seed for $j_{0,1}(\U)$ distinct from $\nu^n_1, \ldots, \nu^n_{n-1}$ by Lemma \ref{lemma: canon}.
        Hence
        \[ M_1 \models j_{0,1}(\U) \text{ has a non-canonical seed via } j^{M_1}_{0,n-1} \]
        And $j^{M_1}_{0,n-1} = j_{1,n}$ so by elementarity, $\U$ has a non-canonical seed via $j_{0,n-1}$ contradicting the minimality of $n$; unless $n=1$, in which case it follows that $\U$ is principal, which is also a contradiction.

        In the third case we apply $j_{1,n}$, which fixes $\lambda$ (since $j(\kappa) > \lambda$), to see that $a$ is as in the claim.
    \end{claimproof}    

    Let $k : M_1 \to M_n$ be the factor embedding corresponding to $a$, where $k([f]) = j_{0,n}(f)(a)$ as in Lemma \ref{lemma: factor triangle}.
    For the rest of the proof, denote $j = j_{0,1}$.
    We will use the following facts without mention.
    \begin{enumerate}
        \item $k(j(f)(j[\lambda])) = j_{0,n}(f)(a)$
        \item $k \circ j = j_{0,n}$
        \item $k(j[\lambda]) = a$
        \item $j \res \lambda \in M_1$
    \end{enumerate}
    For the rest of the proof, denote $\gamma = \crit(k)$ and $\mu = k(\kappa)$.
    \begin{claim}
        $\kappa \leq \gamma \leq \lambda$ and $\mu \leq \lambda$.
    \end{claim}
    \begin{claimproof}
        First, for $\alpha < \kappa$ we have $k(\alpha) = k(j(\alpha)) = j_{0,n}(\alpha) = \alpha$, so $\gamma \geq \kappa$.

        Next we show $\gamma \leq \lambda$.
        Suppose otherwise, so $\crit(k) > \lambda = |j[\lambda]|^{M_1}$ by Lemma \ref{lemma: canon}.
        Then
        \[ a = k(j[\lambda]) = k[j[\lambda]] = j_{0,n}[\lambda] = j_{1,n}(j[\lambda]) = \nu^n_0 \]
        But this contradicts the fact that $\nu^n_0 \subsetneq a$.
        So $\kappa \leq \gamma \leq \lambda$.

        Finally we show $\mu \leq \lambda$.
        Recall $\kappa_1 \cap j[\lambda] = \kappa$ by Lemma \ref{lemma: canon}, and $k(\kappa_1) = k(j(\kappa)) = \kappa_n$.
        So by elementarity
        \[ \mu = k(\kappa_1 \cap j[\lambda]) = k(\kappa_1) \cap k(j[\lambda]) = \kappa_n \cap a \]
        By elementarity, $\mu$ is a cardinal in $M_n$, so $\mu = |\mu|^{M_n} = |\kappa_n \cap a|^{M_n} \leq \lambda$.
    \end{claimproof}

    This claim is where we use the Kunen inconsistency.
    \begin{claim}\label{claim: kunen}
    Let $\l \gamma_i : i \in \omega \r$ be the critical sequence of $k$.
    Then $\sup_i \gamma_i > \lambda$ and if $m$ is largest with $\gamma_m \leq \lambda$ then $\gamma_0, \dots, \gamma_m$ and $\mu$ are inaccessible.
    \end{claim}
    \begin{claimproof}
        Note that $\gamma_i = k^i(\gamma)$.
        Since $M_n \subseteq M_1$, $M_1$ is closed under $\omega$-sequences, and $M_n$ is closed under $\lambda$-sequences, Theorem \ref{theorem: kunen inconsistency} applied to $k$ gives $\lambda < \sup\{ \gamma_i : i \in \omega \}$.
        In particular, $m$ exists, since $\gamma_0 = \gamma \leq \lambda$.

        Now we will show that $\gamma_0, \ldots, \gamma_m$ 
        are inaccessible; that $\mu$ 
        is inaccessible will be immediate since 
        $\mu = \kappa$ (if $\crit(k) > \kappa$) or 
        $\mu = \gamma_1$ (if $\crit(k) = \kappa$), and in the latter case $\gamma_1 = \mu \leq \lambda$, so $m \geq 1$.
        First, notice that $\gamma$ is measurable in $V$.
        Indeed, since $P(\gamma) \subseteq M_1$ we can let $D = \{ X \subseteq \gamma : \gamma \in k(X) \}$, which is a $\gamma$-complete nonprincipal ultrafilter since $M_1$ is closed under $\lambda$-sequences and $\gamma \leq \lambda$.
        Then an easy induction shows that each $\gamma_i$ for $i \leq m$ is inaccessible: if $\gamma_{i-1}$ is inaccessible in $V$ it is inaccessible in $M_1$, so by elementarity $\gamma_i$ is inaccessible in $M_n$, which is closed under $\lambda$-sequences, so $\gamma_i$ is inaccessible in $V$.
    \end{claimproof}

    Let $\U_x = D(j,j[x])$ over $P_\kappa(x)$ be the canonical projection of $\U$ to $P_\kappa(x)$, for each $x \in P_{\gamma_m}(\lambda)$.
    Let $\vec{\U} = \l \U_x : x \in P_{\gamma_m}(\lambda) \r$.
    Since $\gamma_m \leq \lambda < j(\kappa)$ is inaccessible by Claim \ref{claim: kunen}, Lemma \ref{lemma: transport} with $i = j$ and $\delta = \gamma_m$ gives $\vec{\U} \in M_1$.
    Since $M_n$ is closed under $\lambda$-sequences, $k \res \lambda \in M_n$, so $k[\lambda] \in M_n$ and $|k[\lambda]|^{M_n} = \lambda$.
    By the choice of $m$, $\lambda < \gamma_{m+1} = k(\gamma_m)$, so $k[\lambda] \in P_{k(\gamma_m)}(k(\lambda))$, the domain of $k(\vec{\U})$.
    So we may take $\U^* = k(\vec{\U})(k[\lambda]) \in M_n$.
    By elementarity, $M_n \models \U^*$ is an ultrafilter on $P_\mu(k[\lambda])$.

    The next claim essentially says that $\U$ is definable from $\U^*$ and $k$, and the proof is inspired by Solovay's construction of a non-strongly normal supercompact measure.
    This almost gives the contradiction we want, except that $k \notin M_n$.
    The claim after will show that enough of $k$ is in $M_n$.

    For each $ y\in P_\mu(k[\lambda])$ let $D_y = D(k,y)$ over $\pkl$.
    \begin{claim}\label{claim: lim of D_y's}
        For every $X \subseteq \pkl$,
        \[ X \in \U \iff \{ y \in P_\mu(k[\lambda]) : y \in k(X) \} \in \U^* \]
        In other words, $\U = \U^*\text{-}\lim D_y$.
    \end{claim}
    \begin{claimproof}
        Fix $X \subseteq \pkl$.
        For every $x \in P_{\gamma_m}(\lambda)$, since $\U_x$ is derived from $j$ using $j[x]$, and $j[x] \subseteq j(x)$, we have
        \[ j[x] \in j(X) \iff X \cap P_\kappa(x) \in \U_x \]
        Furthermore, this statement is witnessed in $M_1$, since $X, j(X), \vec{\U}, j \res \lambda \in M_1$ and $M_1$ is closed under $\lambda^{<\kappa}$-sequences.
        Define $f = j \res \lambda$.
        Applying $k$, we see that in $M_n$, for all $z \in P_{k(\gamma_m)}(k(\lambda))$ we have
        \[ k(f)[z] \in j_{0,n}(X) \iff k(X) \cap P_\mu(z) \in k(\vec{\U})(z) \]
        Now take $z = k[\lambda]$.
        Then $k(f)[k[\lambda]] = k[f[\lambda]] = k[j[\lambda]] = j_{0,n}[\lambda] = \nu^n_0$, which is of course a seed for $\U$ via $j_{0,n}$.
        Since also $k(\vec{\U})(k[\lambda]) = \U^*$, we get
        \[ X \in \U \iff k(X) \cap P_\mu(k[\lambda]) \in \U^* \]
        as desired.
    \end{claimproof}

    Here is the final claim.
    \begin{claim}\label{claim: Dy in Mn}
        $\l D_y : y \in P_\mu(k[\lambda]) \r \in M_n$.
    \end{claim}
    \begin{claimproof}
        We will show that
        \[ \{ D_y : y \in P_\mu(k[\lambda]) \} = \{ D(k,k[x]) : x \in P_\mu(\lambda) \} \]
        This will suffice, since $\{ D(k,k[x]) : x \in P_\mu(\lambda) \} \in M_n$ by Lemma \ref{lemma: transport}, and $k \res \lambda \in M_n$.
        Notice that:
        \[ X \in D_y \iff y \in k(X) \cap k(P_\kappa(x)) \iff X \cap P_\kappa(x) \in D(k,k[x]) \]
        That is, $D_{k[x]} = D(k,k[x])$.
        This shows the $\subseteq$ direction of the equality.
        For all $y \in P_\mu(k[\lambda])$, we may take $x = k^{-1}[y]$ to see that $D_y = D(k,k[k^{-1}[y]])$.
        This gives the other direction of the equality, so the two sets are indeed equal.
    \end{claimproof}

    Notice that Claims \ref{claim: lim of D_y's} and \ref{claim: Dy in Mn} together show that $\U = \U^*\text{-}\lim D_y \in M_n \subseteq M_1$.
    But this is a contradiction, since a nonprincipal ultrafilter cannot be a member of its own ultrapower.
\end{proof}

Finally, as a corollary we can easily derive the following familiar fact from classical Prikry forcing.

\begin{corollary}\label{corollary: same models}
    Suppose $\U$ is a normal, fine ultrafilter on $\pkl$, and $c,d$ are two supercompact Prikry sequences with respect to $\U$.
    Then $V[c] = V[d]$ iff $c$ and $d$ agree on a tail.
\end{corollary}

\subsection*{Acknowledgements}
The author would like to thank Andreas Lietz, Dima Sinapova, and Jiaming Zhang for helpful comments and suggestions.

\printbibliography
\end{document}